\documentclass[11pt]{amsart}

\usepackage[authoryear,longnamesfirst]{natbib}
\usepackage{amsmath,amssymb}
\usepackage{mathtools}
\usepackage[margin=1in]{geometry}
\usepackage{microtype}
\usepackage{xcolor}
\usepackage[colorlinks,allcolors=blue!50!black]{hyperref}

\newtheorem{thm}{Theorem}[section]
\newtheorem{lem}[thm]{Lemma}
\newtheorem{cor}[thm]{Corollary}
\newtheorem{prop}[thm]{Proposition}
\theoremstyle{definition}
\newtheorem{defn}[thm]{Definition}
\newtheorem{exmp}[thm]{Example}
\theoremstyle{remark}
\newtheorem{rem}[thm]{Remark}
\numberwithin{equation}{section}

\newenvironment{smallbmatrix}{\left[\begin{smallmatrix}}{\end{smallmatrix}\right]}

\newcommand{\dom}[1]{\operatorname{dom}(#1)}
\newcommand{\ran}[1]{\operatorname{ran}(#1)}
\newcommand{\mul}[1]{\operatorname{mul}(#1)}
\newcommand{\diag}{\operatorname{diag}}
\newcommand{\R}{\ensuremath{\mathbb R}}
\newcommand{\C}{\ensuremath{\mathbb C}}

\newcommand{\calA}{\mathcal A}
\newcommand{\calB}{\mathcal B}

\newcommand{\calH}{\mathcal H}
\newcommand{\calL}{\mathcal L}
\newcommand{\calM}{\mathcal M}

\newcommand{\calX}{\mathcal X}

\newcommand{\calZ}{\mathcal Z}
\newcommand{\frakh}{\mathfrak h}
\newcommand{\hplus}{\mathbin{\widehat{+}}}

\begin{document}

\title[Well-posedness of geometric dissipative Hamiltonian systems]{Well-posedness of geometric representations of dissipative Hamiltonian systems on Hilbert spaces}

\author{Volker Mehrmann}
\thanks{V.~Mehrmann (\href{mailto:mehrmann@math.tu-berlin.de}{\texttt{mehrmann@math.tu-berlin.de}}): Institut f\"ur Mathematik, Technische Universit\"at Berlin, Germany}

\author{Till Preuster}
\thanks{T.~Preuster (\href{mailto:till.preuster@math.tu-chemnitz.de}{\texttt{till.preuster@math.tu-chemnitz.de}}): Faculty of Mathematics, Chemnitz University of Technology, Germany}

\thanks{Both authors gratefully acknowledge funding by the Deutsche Forschungsgemeinschaft (DFG, German Research Foundation) -- Project-ID 531152215 -- CRC 1701. This work was initiated during a research visit of V. Mehrmann as Mercator Fellow of the CRC 1701.}



\begin{abstract}
Geometric representations of dissipative Hamiltonian systems describe physical systems by a pair of linear relations, namely a maximally accretive relation, encoding interconnection and dissipation, and a Lagrange structure, encoding energy storage. While this formulation arises naturally from modeling and accommodates algebraic constraints, it does not reflect the dissipative nature of the dynamics in the underlying state space, which is an obstacle to establishing well-posedness and the energy balance, in particular in infinite dimensions. We show that a coercive Lagrange structure induces an energy space in which the dynamical part is accretive, and we characterize when it generates a contraction semigroup. In this case, the system is well posed in the energy space, and its energy, which equals the norm on this space, is nonincreasing along solutions. We further relate our approach to matrix representations 
of finite-dimensional systems and illustrate it by a constrained mechanical system and the symplectic formulation of the wave equation.
\end{abstract}

\maketitle

\section{Introduction}\label{sec:intro}
\noindent Dissipative Hamiltonian and port-Hamiltonian systems provide energy-based modeling paradigms, in which a physical
system is decomposed into energy-storing, energy-dissipating and power-conserving components
\citep{van2002hamiltonian,vanderschaft2014port}. In its geometric form, a linear system describing a dissipative Hamiltonian system is described by
linear relations. A \emph{Dirac structure} encodes the power-conserving interconnection, a \emph{resistive relation}
encodes dissipation, and a \emph{Lagrange structure} $\calL$ encodes energy storage \citep{van2018generalized,mehrmann2023differential,van2023linear,mehrmann2026nonlinear}. Combining the first two into a \emph{maximally accretive
relation} $\calM$, (sometimes also called maximally monotone structure), the dynamical behavior of the system is described by the differential inclusion 
\begin{equation*}
    (x,-\dot x)\in\calM\calL.
\end{equation*}
This formulation, often called \emph{extended dissipative Hamiltonian differential-algebraic equation (DAE)}, arises directly from modeling, it is modular, and it naturally accommodates algebraic
constraints, both those arising from  interconnection (Dirac algebraic constraints) and those arising
from degenerate energy storage (Lagrange algebraic constraints) \citep{van2018generalized}; see also
\citet{BeaMXZ18,GernHR21,mehrmann2023differential}. We will in the following drop the adjective 'extended' and just call the resulting system dissipative Hamiltonian DAE system.

From an analytical point of view, however, the composition $\calM\calL$ is in general multi-valued, and it
does not reflect the dissipative nature of the system in the state space $\calX$. Already for the finite dimensional linear system 
\begin{equation*}
    \dot x=JQx    
\end{equation*}
with complex skew-Hermitian $J=-J^{*}$
and Hermitian positive definite $Q=Q^{*}$,
the Euclidean norm of solutions is not conserved, although
the \emph{stored energy} represented by the quadratic form $\tfrac12\langle Qx,x\rangle$ is. In finite dimensions, where all norms are equivalent, this is not problematic. In infinite dimensions, however, even the existence and uniqueness of solutions is typically obtained from the dissipative nature of the evolution equation, for instance, via the Lumer--Phillips theorem, see e.g. \cite{staffans2005well}. Usually this requires accretivity in the correct space, and the energy is in general not a norm on $\calX$, it may even be degenerate or multi-valued.

Well-posedness of infinite-dimensional dissipative Hamiltonian systems has been established in
non-geometric formulations by means of energy inner products \citep{le2005dirac,JacoZwar12}, and in
\citet{philipp2025infinite} for system nodes on the energetic space of a densely defined, positive form. Conversely, \citet{mehrmann2026dissipative} start from a given generator $A$ and characterize
factorizations $A=DH$ with a prescribed, possibly noncoercive energy operator $H$ with trivial kernel. For infinite-dimensional port-Hamiltonian systems with implicitly defined energy we refer  to \cite{MascvdSc23}, whereas boundary triplet theory for implicit port-Hamiltonian systems is developed in \citet{gernandt2026extension}.
Abstract dissipative Hamiltonian DAEs are studied in \citet{ZwaM24}, and equivalent
representations of geometric systems on Hilbert spaces 
are investigated in \citet{fischer2026descriptor}, and for finite-dimensional systems in \cite{gernandt2022equivalence}. For degenerate Cauchy problems with multi-valued operators, see, e.g.,
\citet{favini1999degenerate,thaller1996factorization,jacob2022solvability,gernandt2023pseudo}.

In this paper, for the case that the Lagrange structure $\calL$ is coercive,
we turn the geometric formulation itself into a well-posed evolution problem.  By the first representation theorem for, not necessarily densely defined, forms
\citep{kato1995,BehrHdS20}, $\calL$ is represented by a closed coercive form $\frakh$, whose domain is the energy
space $\calX_{\frakh}$, and the Hamiltonian $$H_{\frakh}(x)=\tfrac12\frakh[x,x]$$ is the continuous extension of the
energy to $\calX_{\frakh}$. The multi-valued part of $\calL$, which encodes Lagrange algebraic constraints, is
invisible in $\calX_{\frakh}$, and $\calL$ extends to the Riesz isomorphism of $\calX_{\frakh}$. Restricting $\calM\calL$ to
states and flows in $\calX_{\frakh}$ yields an accretive relation $\calA$. Theorem~\ref{thm:main} characterizes the
maximal accretivity of the closure $\overline{\calA}$ by a density condition and that of $\calA$ by a range condition, and
Corollary~\ref{cor:well-posed} yields well-posedness in the energy space and the energy balance. In finite
dimensions, $\calA$ is always maximally accretive, and we describe $\calX_{\frakh}$, $H_{\frakh}$ and $\calA$ in terms of
kernel and image representations, characterize coercivity, and show that the
Lagrange multipliers of both types of algebraic constraints are encoded in the multi-valued parts of $\calL$
and $\calM$, whereas their elimination corresponds to passing to the operator part of $\calA$, i.e., to the flow
of minimal energy norm. We exemplify our results by means of a linear mechanical system with kinematic constraints and the symplectic formulation of the wave equation.

The paper is organized as follows. Section~\ref{sec:relations} recalls linear relations, and
Section~\ref{sec:dHs} introduces the geometric form of dissipative Hamiltonian systems. The energy space is constructed
in Section~\ref{sec:energy}, and the main results are proved in Section~\ref{sec:main}. Finite-dimensional
systems are studied in Sections~\ref{sec:matrix} and \ref{sec:multipliers}, and the wave equation in Section~\ref{sec:wave}.

\section{Linear relations}\label{sec:relations}
\noindent Throughout the paper, $\calH$, $\calH_1$, $\calH_2$ and $\calH_3$ denote complex Hilbert spaces with inner products
$\langle\cdot,\cdot\rangle$, linear in the first and antilinear in the second entry. We omit the index of the space whenever no confusion can arise. A \emph{linear relation} from $\calH_1$ to $\calH_2$ is a linear subspace $A\subset\calH_1\times\calH_2$. If $\calH_1=\calH_2=\calH$, we call $A$ a
linear relation \emph{in} $\calH$. Its \textit{domain, range, kernel} and \textit{multi-valued part} are defined by
\begin{align*}
    \dom{A} & \coloneqq \left\lbrace x \in \calH_1 \colon \exists \, y \in \calH_2 \ \text{s.t. } (x,y) \in A \right\rbrace, &
    \ran{A} & \coloneqq \left\lbrace y \in \calH_2 \colon \exists \,  x \in \calH_1 \ \text{s.t. } (x,y) \in A \right\rbrace, \\
    \operatorname{ker}(A) & \coloneqq \left\lbrace x \in \calH_1 \colon (x,0) \in A \right\rbrace, &
    \mul{A} & \coloneqq \left\lbrace y \in \calH_2 \colon (0,y) \in A \right\rbrace.
\end{align*}
Identifying an operator from $\calH_1$ to $\calH_2$ with its graph, $A$ is an operator precisely when
$\mul{A}=\{0\}$. The advantage of this framework is that \textit{inverses}, \textit{products} and
\textit{adjoints} always exist as relations. Precisely, for a linear relation $A$ from $\calH_1$ to $\calH_2$ and a
linear relation $B$ from $\calH_2$ to $\calH_3$,
\begin{align*}
    A^{-1} & \coloneqq \left\lbrace (y,x) \colon (x,y)\in A \right\rbrace; \\
   BA & \coloneqq \left\lbrace (x,z) \colon \exists y \in \calH_2 \ \text{s.t. } (x,y)\in A,\ (y,z)\in B \right\rbrace ; \\
    A^{*} & \coloneqq \left\lbrace (u,v) \colon \langle v,x\rangle
    =\langle u,y\rangle
    \ \text{for all } (x,y)\in A \right\rbrace ,
\end{align*}
where $A^{-1} \subset \calH_2\times\calH_1, BA \subset \calH_1\times\calH_3$ and $A^* \subset \calH_2\times\calH_1$.
Note that the adjoint is always a closed linear relation. 

Several notions of sums appear in this paper. For linear relations $A,B$ from $\calH_1$ to $\calH_2$ and
$\lambda\in\C$, the \emph{sum}, the \emph{componentwise sum} and the \emph{scalar multiple} are defined by
\begin{align*}
    A+B &\coloneqq \left\lbrace (x,y+z)\colon (x,y)\in A,\ (x,z)\in B \right\rbrace,\\
    A\hplus B &\coloneqq \left\lbrace (x+u,y+v)\colon (x,y)\in A,\ (u,v)\in B \right\rbrace,\\
    \lambda A &\coloneqq \left\lbrace (x,\lambda y)\colon (x,y)\in A \right\rbrace.
\end{align*}
Finally, $\oplus$ denotes the orthogonal sum of closed subspaces of a Hilbert space.

Let $A$ be a closed linear relation in $\calH$ with $\mul{A}=\mul{A^{*}}$. Then
$\calH=\calH_{\mathrm{op}}\oplus\mul{A}$ with $\calH_{\mathrm{op}}\coloneqq(\mul{A})^{\perp}=\overline{\dom{A}}$, and,
denoting by $P_{\mathrm{op}}$ the orthogonal projection onto $\calH_{\mathrm{op}}$, the relation $A$ is the
componentwise orthogonal sum
\begin{equation*}
    A=A_{\mathrm{op}}\mathbin{\widehat{\oplus}}A_{\mathrm{mul}},
\end{equation*}
where
\begin{align*}
    A_{\mathrm{op}} \coloneqq\bigl\{(x,P_{\mathrm{op}}y)\colon(x,y)\in A\bigr\}, \qquad A_{\mathrm{mul}}\coloneqq\{0\}\times\mul{A},
\end{align*}
of the densely defined closed operator $A_{\mathrm{op}}$ in $\calH_{\mathrm{op}}$, the \emph{operator part} of $A$,
and the purely multi-valued relation $A_{\mathrm{mul}}$ in $\mul{A}$; see \citet[Thm.~1.3.16]{BehrHdS20}. A relation $A$ is
\emph{self-adjoint} if $A=A^{*}$; equivalently, $A$ is a \textit{Lagrangian subspace}
of $\mathcal{H}\times\mathcal{H}$. 
A linear relation $A \subset \calH \times \calH$ is \emph{accretive} if 
\begin{equation*}
    \operatorname{Re}\langle y,x\rangle \geq 0 \qquad \text{for all } (x,y)\in A
\end{equation*}
and \emph{maximally accretive} if, in addition, it has no proper
accretive extension, which is equivalent to $\operatorname{ran}(\lambda I+A)=\mathcal{H}$ for some (and hence for all) $\lambda \in \C_+$. A maximally accretive relation $A$ is closed and satisfies $\mul{A}=\mul{A^{*}}=(\dom{A})^{\perp}$.
Hence, $A_{\mathrm{op}}$ is a densely defined, maximally accretive operator in $\calH_{\mathrm{op}}=\overline{\dom{A}}$,
and by the Lumer--Phillips theorem, $-A_{\mathrm{op}}$ generates a contraction semigroup on $\calH_{\mathrm{op}}$, cf.\ \citet[Lem.~1.6.2 and Thm.~1.6.12]{BehrHdS20}.
By $\operatorname{gr}(M)$ we denote the graph of an operator $M$. 

Throughout this note, we write $\calB(\calH)$ for the space of bounded, everywhere defined linear operators in $\calH$. 

\section{Geometric representation of dissipative Hamiltonian systems}\label{sec:dHs}
\noindent In this section we recall the geometric description of dissipative Hamiltonian systems, see  \cite{mehrmann2023differential,GernHR21}.
\begin{defn}\label{def:dHs}
Let $\mathcal{X}$ be a Hilbert space, identified with its dual via the Riesz isomorphism.
Let $\mathcal{M}\subset\mathcal{X}\times\mathcal{X}$ be a maximally accretive relation and let $\mathcal{L}\subset\mathcal{X}\times\mathcal{X}$ be a Lagrange structure, i.e., a self-adjoint relation in $\calX$. The pair $(\mathcal{M},\mathcal{L})$ defines a \textit{geometric representation of a dissipative Hamiltonian system}. The dynamical system associated with $(\mathcal{M},\mathcal{L})$ is given by the set-valued Cauchy problem
\begin{equation}\label{eq:pH_dynamics}
  (x,-\dot x) \in \calM \calL ,\qquad x(0)=x_0 .
\end{equation}
\end{defn}
To show well-posedness of the differential inclusion \eqref{eq:pH_dynamics}, we first consider an example on a finite-dimensional state space.
\begin{exmp}\label{ex:finite-dim}
    Let $J \in \C^{n \times n}$ be skew-adjoint and $Q \in \C^{n \times n}$ be self-adjoint and positive definite, i.e., $J=-J^*, Q=Q^*>0$. Taking $\calM \coloneqq \operatorname{gr}(-J)$ and $\calL \coloneqq \operatorname{gr}(Q)$ in Definition~\ref{def:dHs} yields the geometric dissipative Hamiltonian system defined by $(J,Q)$ on $\calX = \C^n$ with dynamics
    \begin{equation*}
        \dot x(t) = JQx(t), \qquad x(0)=x_0 .
    \end{equation*}
    This system has the unique global solution $x(t)=e^{tJQ}x_{0}$. However, the Euclidean norm of the solution is in general not constant, since $JQ$ is in general not skew-adjoint with respect to the Euclidean inner product, 
    %
    unless $J$ and $Q$ commute. In contrast, $JQ$ is skew-adjoint with respect to the energy inner product $\langle x,y\rangle_{Q}\coloneqq\langle Qx,y\rangle$,
which is precisely the closed form corresponding to $\calL$ in Theorem~\ref{thm:first-rep}  below. Hence, $e^{tJQ}$ is unitary on $(\C^{n},\langle\cdot,\cdot\rangle_{Q})$, and the Hamiltonian
$\tfrac12\|x(t)\|_{Q}^{2}=\tfrac12\langle Qx(t),x(t)\rangle$ is conserved along solutions. \qed 
\end{exmp}
Example~\ref{ex:finite-dim} shows that the product $\calM\calL$ in Definition~\ref{def:dHs} is, in general, not accretive with respect to a given inner product of $\calX$, even though $\calM$ is. In $\C^{n}$ this is not problematic in establishing existence and uniqueness of solutions. In infinite-dimensional spaces, however, existence of solutions is typically established by exploiting the dissipative structure of the system itself, for instance via the Lumer--Phillips theorem. Hence, the lack of structure of $\calM\calL$ in $\calX$ may be an obstacle.

\section{The energy space}\label{sec:energy}
\noindent Example~\ref{ex:finite-dim} suggests that the dynamics~\eqref{eq:pH_dynamics} should not be studied in $\calX$ itself, but in a space whose norm measures the energy stored in the system. In this section, we construct this energy space directly from the Lagrange structure $\calL$, using the correspondence between self-adjoint relations and sesquilinear forms.

\subsection{Sesquilinear forms and the first representation theorem}
\noindent A \emph{sesquilinear form} $\frakh$ in $\calH$ is a mapping
\begin{equation*}
    \frakh\colon \dom{\frakh} \times \dom{\frakh} \to \C,
\end{equation*}
defined on a linear subspace $\dom{\frakh}\subset\calH$, which need not be dense, that is linear in the first and antilinear in the second entry. It is \emph{symmetric} if
\begin{equation*}
    \frakh[x,z] = \overline{\frakh[z,x]} \qquad \text{for all } x,z \in \dom{\frakh}.
\end{equation*}
A symmetric form $\frakh$ is \emph{semibounded} if there exists $\gamma\in\R$ with
\begin{equation}\label{eq:lower-bound}
    \frakh[x,x]\geq\gamma\|x\|^{2} \qquad \text{for all } x\in\dom{\frakh}.
\end{equation}
The largest such $\gamma$ is the \emph{lower bound} of $\frakh$, and $\frakh$ is \emph{coercive} if \eqref{eq:lower-bound} holds for some $\gamma>0$. If $\frakh$ is semibounded with lower bound $\gamma$ and $a<\gamma$, then
\begin{equation}\label{coerwitha}
    \langle x,z\rangle_{\frakh-a}\coloneqq\frakh[x,z]-a\langle x,z\rangle    
\end{equation}
defines an inner product on $\dom{\frakh}$. The form $\frakh$ is \emph{closed} if $\dom{\frakh}$ is complete with respect to the induced norm. Since these norms are equivalent for different $a<\gamma$, this closedness does not depend on $a$. A linear subspace of $\dom{\frakh}$ is a \emph{core} of $\frakh$ if it is dense in  $\dom{\frakh}$ with respect to this norm. Analogously, a self-adjoint relation $A$ in $\calH$ is \emph{semibounded} if there exists $\gamma\in\R$ with $\langle y,x\rangle\geq\gamma\|x\|^{2}$ for all $(x,y)\in A$, and its lower bound is the largest such $\gamma$.

The first representation theorem, due to \citet[Ch.~VI]{kato1995} for densely defined forms and extended to the nondensely defined case in \citet[Thm.~5.1.18 and Cor.~5.1.20]{BehrHdS20}, states that closed semibounded forms and semibounded self-adjoint relations are in one-to-one correspondence. 
\begin{thm}\label{thm:first-rep}
For every closed semibounded form 
\begin{equation*}
    \frakh\colon \dom{\frakh} \times \dom{\frakh} \to \C,
\end{equation*} 
in $\mathcal{H}$ there is a unique semibounded self-adjoint relation $A_{\frakh}$ in $\mathcal{H}$ with $\operatorname{dom}A_{\frakh}\subset\operatorname{dom}\frakh$ and
\begin{equation}\label{eq:first-rep}
  \frakh[x,z]=\langle y,z\rangle,\qquad (x,y)\in A_{\frakh},\ z\in\operatorname{dom}\frakh.
\end{equation}
Moreover, $\frakh$ and $A_{\frakh}$ have the same lower bound, $\operatorname{dom}A_{\frakh}$ is a core of $\frakh$, and $\operatorname{mul}A_{\frakh}=(\operatorname{dom}\frakh)^{\perp}$. Conversely, every semibounded self-adjoint relation in $\mathcal{H}$ is of the form $A_{\frakh}$ for a unique closed semibounded form $\frakh$.
\end{thm}
Since $\operatorname{mul}A_{\frakh}=(\dom{\frakh})^{\perp}$, the right-hand side of \eqref{eq:first-rep} does not depend on the choice of $y$ with $(x,y)\in A_{\frakh}$. In this sense, the multi-valued part of
$A_{\frakh}$ is invisible on the form domain. Lemma~\ref{lem:energy} below makes this precise for coercive forms and shows that $A_{\frakh}$ extends to a bounded operator from the form domain into its antidual. It is this mechanism that we exploit for the Lagrangian structure of a geometric representation of a dissipative Hamiltonian
system. 

\subsection{The energy space of a Lagrange structure}
\noindent From now on, let $\calL$ be a Lagrange structure in the Hilbert space $\calX$ which is \emph{coercive}, i.e., there exists $\gamma>0$ such that
\begin{equation}\label{eq:L-coercive}
    \langle e,x\rangle\geq\gamma\|x\|^{2} \qquad \text{for all } (x,e)\in\calL.
\end{equation}
Note that $\langle e,x\rangle=\langle x,e\rangle\in\R$ for $(x,e)\in\calL$, since $\calL$ is self-adjoint. By Theorem~\ref{thm:first-rep}, there exists a unique closed semibounded form $\frakh$ in $\calX$ with $\calL=A_{\frakh}$, and $\frakh$ has the same lower bound as $\calL$. In particular, $\frakh[x,x]\geq\gamma\|x\|^{2}$ for all $x\in\dom{\frakh}$, i.e., $\frakh$ is coercive. For $(x,e)\in\calL$, the energy $\tfrac12\langle e,x\rangle=\tfrac12\frakh[x,x]$ is thus defined by the quadratic form of $\frakh$, which is defined on the larger set $\dom{\frakh}\supset\dom{\calL}$. This motivates the following definition.

\begin{defn}\label{def:energy-space}
The \emph{energy space} of $\calL$ is the space $\calX_{\frakh}\coloneqq\dom{\frakh}$, equipped with the inner product and norm
\begin{equation}\label{eq:energy_inner_product}
    \langle x,z\rangle_{\frakh}\coloneqq\frakh[x,z], \qquad \|x\|_{\frakh}\coloneqq\frakh[x,x]^{1/2},
\end{equation}
$x,z\in\dom{\frakh}$. Its \textit{antidual}, the space of bounded antilinear functionals on $\calX_{\frakh}$, is denoted by $\calX_{\frakh}'$. The \emph{Hamiltonian} of $\calL$ is
\begin{align}\label{eq:Hamiltonian}
    H_{\frakh}\colon\calX_{\frakh}\to[0,\infty),\qquad H_{\frakh}(x)\coloneqq\tfrac12\frakh[x,x]=\tfrac12\|x\|_{\frakh}^{2}.
\end{align}
\end{defn}
By \eqref{eq:first-rep}, $H_{\frakh}(x)=\tfrac12\langle e,x\rangle$ for all $(x,e)\in\calL$, i.e., on $\dom{\calL}$, the Hamiltonian coincides with the energy defined by the Lagrange structure. Since $\dom{\calL}$ is a core of $\frakh$ and $H_{\frakh}$ is continuous on $\calX_{\frakh}$, the Hamiltonian $H_{\frakh}$ is the unique continuous extension of this energy to the energy space. In this sense,
$\calX_{\frakh}$ consists of all states of finite energy. 

Since $\frakh$ is closed and coercive, one may choose $a=0$ in \eqref{coerwitha}, so that $\calX_{\frakh}$ is a Hilbert space, called \emph{energy space} in the PDE literature, see, e.g., \citet{zeidler1995applied}, \citet{johnson1987numerical} and \citet[Rem.~20]{philipp2025infinite}. By \eqref{eq:lower-bound}, it is continuously embedded in $\calX$ via the inclusion mapping
\begin{equation*}
    \iota : \calX_\frakh \to \calX, \qquad \iota x = x
\end{equation*}
with $\|\iota x\|\leq\gamma^{-1/2}\|x\|_{\frakh}$ for $x\in\calX_{\frakh}$. Hence, the operators
\begin{alignat*}{2}
  \iota'     &\colon \calX\to\calX_{\frakh}',          &\qquad (\iota'e)(z)      &\coloneqq \langle e,z\rangle,\\
  R_{\frakh} &\colon \calX_{\frakh}\to\calX_{\frakh}', &       (R_{\frakh}x)(z) &\coloneqq \frakh[x,z],
\end{alignat*}
$z\in\calX_{\frakh}$, are bounded, and by the Riesz representation theorem,
$R_{\frakh}$ is an isometric isomorphism. Note that
\begin{equation*}
    (\calX_{\frakh},\calX,\calX_{\frakh}')
\end{equation*} is a \emph{Gelfand triple}, i.e., an evolution triple in the sense of
\citet[Sec.~23.4]{zeidler1990nonlinear}, if and only if $\calL$ is an operator. Here, this means that $\calX_{\frakh}$ is
continuously and densely embedded in $\calX$, so that $\iota'$ embeds $\calX$, identified with its antidual,
continuously and densely into $\calX_{\frakh}'$. Indeed, $\iota$ is continuous and injective, and
\begin{equation*}
    \ker\iota'=(\dom{\frakh})^{\perp}=\mul{\calL}    
\end{equation*}
by Theorem~\ref{thm:first-rep}, so that $\dom{\frakh}$ is dense and
$\iota'$ is injective if and only if $\mul{\calL}=\{0\}$. In general, replacing $\calX$ by
$\calX_0\coloneqq\overline{\dom{\frakh}}=(\mul{\calL})^{\perp}$ yields the Gelfand triple $(\calX_{\frakh},\calX_0,\calX_{\frakh}')$.
\begin{rem}\label{rmk:nonnegative}
The construction of the energy space extends to Lagrange structures that are only nonnegative, i.e.,
$\langle e,x\rangle\geq0$ for all $(x,e)\in\calL$, by passing to a factor space. In this case, $\frakh$ is a closed
nonnegative form, and by the second representation theorem \citep[Thm.~5.1.23]{BehrHdS20}, its kernel
$\{x\in\dom{\frakh}\colon\frakh[x,x]=0\}$ equals $\ker\calL$, i.e., it consists of the states with zero energy.
 Hence, $\frakh$ induces an inner product on $\dom{\frakh}/\ker\calL$, and the energy space is the completion of this factor space with respect to $\|[x]\|_{\frakh}=\frakh[x,x]^{1/2}$. Precisely, states differing by a state of zero energy are identified, cf.\ the energetic space in \citet{philipp2025infinite} for positive forms.\qed
\end{rem}

\begin{lem}\label{lem:energy}
Let $\calL$ be a Lagrange structure satisfying \eqref{eq:L-coercive}, and let
$\frakh$ be the associated closed coercive form. Then the following assertions hold.
\begin{enumerate}
    \item[(a)] $\calL^{-1}\in\calB(\calX)$ is self-adjoint and nonnegative with
    $\|\calL^{-1}\|\leq\gamma^{-1}$, $\ran{\calL^{-1}}=\dom{\calL}$ and
    $\ker\calL^{-1}=\mul{\calL}=(\dom{\frakh})^{\perp}$.
    \item[(b)] For $x\in\calX_{\frakh}$ and $e\in\calX$, we have
    \begin{equation*}
        (x,e)\in\calL \qquad \text{if and only if} \qquad R_{\frakh}x=\iota'e.
    \end{equation*}
    \item[(c)] The relation $\iota'\calL=\{(x,\iota'e)\colon(x,e)\in\calL\}$ is an operator from $\dom{\calL}$ into $\calX_{\frakh}'$, and $R_{\frakh}$ is its unique bounded extension to $\calX_{\frakh}$.
\end{enumerate}
\end{lem}
\begin{proof}
(a) For $(x,e)\in\calL$, \eqref{eq:L-coercive} and the Cauchy--Schwarz
inequality yield $\gamma\|x\|^{2}\leq\langle e,x\rangle\leq\|e\|\|x\|$, i.e.,
$\|x\|\leq\gamma^{-1}\|e\|$. Hence, $\ker\calL=\{0\}$, so that $\calL^{-1}$ is
an operator with $\|\calL^{-1}e\|\leq\gamma^{-1}\|e\|$ for $e\in\ran{\calL}$.
Since $\calL$ is closed, this estimate shows that $\ran{\calL}$ is closed, and
since $$\ran{\calL}^{\perp}=\ker\calL^{*}=\ker\calL=\{0\},$$ we obtain
$\ran{\calL}=\calX$. Thus, $\calL^{-1}\in\calB(\calX)$, and
$\calL^{-1}$ is self-adjoint, as $(\calL^{-1})^{*}=(\calL^{*})^{-1}=\calL^{-1}$.
It is nonnegative, since $\langle\calL^{-1}e,e\rangle=\langle x,e\rangle\geq0$
for $(x,e)\in\calL$. The remaining identities follow from the definition of
the inverse and Theorem~\ref{thm:first-rep}.

(b) If $(x,e)\in\calL$, then \eqref{eq:first-rep} yields
$\frakh[x,z]=\langle e,z\rangle$ for all $z\in\dom{\frakh}$, i.e.,
$R_{\frakh}x=\iota'e$. Conversely, let $R_{\frakh}x=\iota'e$ and set
$\tilde x\coloneqq\calL^{-1}e$. Then $(\tilde x,e)\in\calL$, so that
$R_{\frakh}\tilde x=\iota'e=R_{\frakh}x$ by the first part. Since $R_{\frakh}$
is injective, $x=\tilde x$, and hence $(x,e)\in\calL$.

(c) If $(x,e_1),(x,e_2)\in\calL$, then $e_1-e_2\in\mul{\calL}=(\dom{\frakh})^{\perp}$ by linearity
and (a), and hence 
\begin{equation*}
    (\iota'e_1)(z)-(\iota'e_2)(z)=\langle e_1-e_2,z\rangle=0    
\end{equation*}
for all $z\in\calX_{\frakh}$,
i.e., $\iota'e_1=\iota'e_2$. Hence $\{0\}=\iota' \mul{\calL}=\mul{\iota' \calL}$ which proves that $\iota'\calL$ is an operator from $\dom \calL$ into $\calX_\frakh'$. This operator, also denoted by $\iota'\calL$, coincides with $R_{\frakh}$ on $\dom{\calL}$ by (b). Since $\dom{\calL}$
is a core of $\frakh$, i.e., dense in $\calX_{\frakh}$, and $R_{\frakh}$ is
bounded, $R_{\frakh}$ is the unique bounded extension of $\iota'\calL$ to
$\calX_{\frakh}$.
\end{proof}

\begin{rem}
In Example~\ref{ex:finite-dim}, the form associated with $\calL=\operatorname{gr}(Q)$ is $\frakh[x,z]=\langle Qx,z\rangle$ with $\dom{\frakh}=\C^{n}$, so that $\calX_{\frakh}=(\C^{n},\langle\cdot,\cdot\rangle_{Q})$ and $H_{\frakh}(x)=\tfrac12\langle Qx,x\rangle$ is the Hamiltonian of Example~\ref{ex:finite-dim}. Identifying $\calX_{\frakh}'$ with $\C^{n}$ via the standard inner product, $\iota'$
becomes the identity and $R_{\frakh}$ becomes $Q$. \qed
\end{rem}

\section{Well-posedness and dissipativity in the energy space}\label{sec:main}
\noindent Throughout this section, let $(\calM,\calL)$ be a geometric representation of dissipative Hamiltonian
system as in Definition~\ref{def:dHs} such that $\calL$ satisfies
\eqref{eq:L-coercive}, and let $\frakh$, $\calX_{\frakh}$, $H_{\frakh}$, $\iota'$ and
$R_{\frakh}$ be as in Section~\ref{sec:energy}. We replace the composition
$\calM\calL$ by its counterpart in the energy space. To this end, the Lagrange structure is replaced by its bounded extension $R_{\frakh}$ from Lemma~\ref{lem:energy}(c),
and $\calM$ is restricted to flows in $\calX_{\frakh}$. This leads to the
relation
\begin{equation}\label{eq:A}
    \calA\coloneqq \left\lbrace(x,f)\in\calX_{\frakh}\times\calX_{\frakh}\colon \begin{array}{c}
        \exists\,e\in\calX \text{ s.t. }  \\
         R_{\frakh}x=\iota'e,(e,f)\in\calM
    \end{array}\right\rbrace
\end{equation}
in $\calX_{\frakh}$. By Lemma~\ref{lem:energy}(b),
\begin{equation*}
    \calA= \left\lbrace(x,f)\in\calM\calL\colon x,f\in\dom{\frakh}\right\rbrace,
\end{equation*}
i.e., $\calA$ consists of those elements of $\calM\calL$ whose state and flow
both lie in the energy space. In particular, every solution of
$(x,-\dot x)\in\calA$ is a solution of \eqref{eq:pH_dynamics}. In the
following we make repeated use of the sum
\begin{equation*}
    \calL^{-1}+\calM=\{(e,\calL^{-1}e+f)\colon(e,f)\in\calM\}.
\end{equation*}

\begin{thm}\label{thm:main}
Let $\calM\subset\calX\times\calX$ be maximally accretive and let $\calL$ be a Lagrange structure satisfying
\eqref{eq:L-coercive}. Then the following hold.
\begin{enumerate}
    \item[(a)] $\calA$ and its closure $\overline{\calA}
    $ are accretive in $\calX_{\frakh}$.
    \item[(b)] $\ran{I+\calA}=\ran{\calL^{-1}+\calM}\cap\dom{\frakh}$.
    \item[(c)] $\overline{\calA}$ is maximally accretive in $\calX_{\frakh}$ if and only if
    \begin{equation}\label{eq:dense-cond}
        \ran{\calL^{-1}+\calM}\cap\dom{\frakh}\ \text{is dense in}\ \calX_{\frakh}.
    \end{equation}
    \item[(d)] $\calA$ is maximally accretive in $\calX_{\frakh}$ if and only if
    \begin{equation}\label{eq:range-cond}
        \dom{\frakh}\subset\ran{\calL^{-1}+\calM}.
    \end{equation}
    In this case, $\calA$ is closed, i.e., $\calA=\overline{\calA}$.
\end{enumerate}
\end{thm}
\begin{proof}
(a) Let $(x,f)\in\calA$ and let $e$ be as in \eqref{eq:A}. By Lemma~\ref{lem:energy}(b), $(x,e)\in\calL$, and
since $f\in\dom{\frakh}$, \eqref{eq:first-rep} yields $\frakh[x,f]=\langle e,f\rangle$. By the symmetry of $\frakh$,
\begin{equation}\label{eq:power-balance}
    \langle f,x\rangle_{\frakh}=\overline{\frakh[x,f]}=\langle f,e\rangle,
\end{equation}
and $\operatorname{Re}\langle f,e\rangle\geq0$, since $(e,f)\in\calM$ and $\calM$ is accretive. Hence, $\calA$ is
accretive. If $(x,f)\in\overline{\calA}$, then there exist $(x_n,f_n)\in\calA$ with $(x_n,f_n)\to(x,f)$ in
$\calX_{\frakh}\times\calX_{\frakh}$, and continuity of the inner product yields
$\operatorname{Re}\langle f,x\rangle_{\frakh}=\lim_{n\to\infty}\operatorname{Re}\langle f_n,x_n\rangle_{\frakh}\geq0$.
Thus, $\overline{\calA}$ is accretive as well.

(b) Since $\dom{\calA}\subset\dom{\calL}=\ran{\calL^{-1}}$ and $\calL^{-1}$ is an operator, we have
$\ran{I+\calA}=\ran{(I+\calA)\calL^{-1}}$ and $(I+\calA)\calL^{-1}=\calL^{-1}+\calA\calL^{-1}$. As
$\dom{\calL}\subset\dom{\frakh}$, we have $\calA=\calM\calL\cap(\calX\times\dom{\frakh})$. Moreover, since
$\ran{\calL}=\dom{\calL^{-1}}=\calX$ by Lemma~\ref{lem:energy}(a), \citet[Lem.~1.1.4]{BehrHdS20} yields
$\calL\calL^{-1}=I\hplus(\{0\}\times\mul{\calL})$, and hence
\begin{align*}
    \calM\calL\calL^{-1} 
    &=\{(e,f)\colon \exists\, m\in\mul{\calL} \text{ s.t. } (e+m,f)\in\calM\} \\
    &=\calM\hplus(\mul{\calL}\times\{0\}).
\end{align*}
This yields
\begin{equation}\label{eq:ALinv}
    \calA\calL^{-1}=\bigl(\calM\hplus(\mul{\calL}\times\{0\})\bigr)\cap(\calX\times\dom{\frakh}).
\end{equation}
Since $\ker\calL^{-1}=\mul{\calL}$ and $\ran{\calL^{-1}}\subset\dom{\frakh}$, we conclude that
\begin{equation*}
    \ran{I+\calA}=\ran{\calL^{-1}+\calM}\cap\dom{\frakh}
\end{equation*}
as the second summand in \eqref{eq:ALinv} does not contribute to the range.

(c) For $(x,f)\in\calA$, accretivity yields
\begin{equation*}
    \|x\|_{\frakh}^{2}\leq\operatorname{Re}\langle x+f,x\rangle_{\frakh}\leq\|x+f\|_{\frakh}\|x\|_{\frakh}.
\end{equation*}
Hence, $T\coloneqq(I+\calA)^{-1}$ is an operator from $\ran{I+\calA}$ onto $\dom{\calA}$ with
$\|Tg\|_{\frakh}\leq\|g\|_{\frakh}$, which extends uniquely to a contraction $\widetilde T$ with
$\dom{\widetilde T}=\overline{\ran{I+\calA}}^{\calX_{\frakh}}$. 
We obtain
\begin{equation*}
    (I+\overline{\calA})^{-1}=\overline{(I+\calA)^{-1}}^{\calX_{\frakh}\times\calX_{\frakh}}
    =\overline{T}^{\calX_{\frakh}\times\calX_{\frakh}}=\widetilde T,
\end{equation*}
and therefore $\ran{I+\overline{\calA}}=\dom{\widetilde T}=\overline{\ran{I+\calA}}^{\calX_{\frakh}}$. The assertion then
follows from (a) and (b).

(d) By (a), $\calA$ is accretive, and hence it is maximally accretive if and only if
$\ran{I+\calA}=\calX_{\frakh}=\dom{\frakh}$. 
\end{proof}

If $\dom{\frakh}$ is dense, this is the construction in \citet[Prop.~31]{philipp2025infinite} without ports,
whose density assumption amounts to \eqref{eq:dense-cond} together with the density of $\dom{\calA}$ in
$\calX_{\frakh}$. The latter only ensures that $\overline{\calA}$ is an operator.

The following corollary constitutes the main result of this work and concerns well-posedness and the energy balance equation for geometric representations of dissipative Hamiltonian systems. It relies on the decomposition of a maximally accretive relation into its operator part and its purely multi-valued part. The solution of the associated Cauchy problem by the semigroup generated by the operator
part, is classical, see \citet{brezis1973} for maximally monotone operators, where the operator part is
the minimal section, \citet{favini1993multivalued,favini1999degenerate} for
multi-valued linear operators and degenerate semigroups, and \citet{thaller1996factorization,jacob2022solvability,gernandt2023pseudo} for abstract differential-algebraic equations. The main point of the present paper is that, for a geometric representation of a dissipative Hamiltonian system, this machinery does not apply to $\calM\calL$ in $\calX$, but to its counterpart $\calA$ in the energy space of $\calL$.

\begin{cor}\label{cor:well-posed}
Let the assumptions of Theorem~\ref{thm:main} and \eqref{eq:dense-cond} hold. Define
\begin{equation*}
    \calX_0 \coloneqq \overline{\dom{\overline{\calA}}}^{\calX_{\frakh}}
\end{equation*}
and let $\overline{\calA}_{\mathrm{op}}$ be the operator part of
$\overline{\calA}$, see Section~\ref{sec:relations}. Then $-\overline{\calA}_{\mathrm{op}}$ generates a contraction
semigroup $(T(t))_{t\geq0}$ on $\calX_0$. For every $x_0\in\dom{\overline{\calA}}$, the function
\begin{equation}
    x(t)\coloneqq T(t)x_0
\end{equation}
is the unique $x\in C^{1}([0,\infty);\calX_{\frakh})$ with
\begin{equation*}
    x(0)=x_0, \qquad \text{and} \qquad (x(t),-\dot x(t))\in\overline{\calA}    
\end{equation*}
for all $t\geq0$, and $t\mapsto H_{\frakh}(x(t))$ is nonincreasing. If, in addition, $(x(t),-\dot x(t))\in\calA$ for all $t\geq0$, e.g., if $\calA$ is closed, then
$x$ solves \eqref{eq:pH_dynamics}, and for every $t\geq0$ and every $e(t)\in\calX$ with $(x(t),e(t))\in\calL$
and $(e(t),-\dot x(t))\in\calM$,
\begin{equation*}
    \frac{\mathrm{d}}{\mathrm{d}t}\,H_{\frakh}(x(t))=\operatorname{Re}\langle\dot x(t),e(t)\rangle\leq0.
\end{equation*}
\end{cor}
\begin{proof}
By Theorem~\ref{thm:main}(c), $\overline{\calA}$ is maximally accretive in $\calX_{\frakh}$. Hence, by
Section~\ref{sec:relations}, applied in the Hilbert space $\calX_{\frakh}$, we have
$\calX_0=(\mul{\overline{\calA}})^{\perp}$, the operator part $\overline{\calA}_{\mathrm{op}}\subset\overline{\calA}$ is a
densely defined, maximally accretive operator in $\calX_0$, and $-\overline{\calA}_{\mathrm{op}}$ generates a
contraction semigroup on $\calX_0$. For $x_0\in\dom{\overline{\calA}}=\dom{\overline{\calA}_{\mathrm{op}}}$, the
function $x(t)=T(t)x_0$ is continuously differentiable with $x(t)\in\dom{\overline{\calA}}$ and
$\dot x(t)=-\overline{\calA}_{\mathrm{op}}x(t)$, i.e., $(x(t),-\dot x(t))\in\overline{\calA}_{\mathrm{op}}\subset\overline{\calA}$.
If $y$ is another such function, then $d\coloneqq x-y$ satisfies $(d(t),-\dot d(t))\in\overline{\calA}$ and
$d(0)=0$, so that
\begin{equation*}
    \tfrac{\mathrm{d}}{\mathrm{d}t}\|d(t)\|_{\frakh}^{2}=-2\operatorname{Re}\langle-\dot d(t),d(t)\rangle_{\frakh}\leq0
\end{equation*}
by Theorem~\ref{thm:main}(a), and hence $d=0$. In the same way, accretivity of $\overline{\calA}$ yields
\begin{equation*}
    \tfrac{\mathrm{d}}{\mathrm{d}t}H_{\frakh}(x(t))=-\operatorname{Re}\langle-\dot x(t),x(t)\rangle_{\frakh}\leq0.
\end{equation*}
Finally, if $(x(t),-\dot x(t))\in\calA$ for all $t\geq0$, then $(x(t),-\dot x(t))\in\calM\calL$, i.e., $x$
solves \eqref{eq:pH_dynamics}, and \eqref{eq:power-balance} with $f=-\dot x(t)$ and $e=e(t)$ yields
\begin{equation*}
   \tfrac{\mathrm{d}}{\mathrm{d}t}H_{\frakh}(x(t))=\operatorname{Re}\langle\dot x(t),x(t)\rangle_{\frakh}
    =\operatorname{Re}\langle\dot x(t),e(t)\rangle,
\end{equation*}
which is nonpositive since $(e(t),-\dot x(t))\in\calM$ and $\calM$ is accretive.
\end{proof}


\begin{rem}\label{rmk:dense-cond}
In general, $\calA$ is not closed, which is why the closure is needed in Theorem~\ref{thm:main}(c). For
instance, if $Q\geq I$ is an unbounded self-adjoint operator in $\calX$, $\calM\coloneqq\operatorname{gr}(0)$ and
$\calL\coloneqq\operatorname{gr}(Q)$, then $\calX_{\frakh}=\dom{Q^{1/2}}$ and $\calA=\{(x,0)\colon x\in\dom{Q}\}$. Equivalently, $\calA$ coincides with (the graph of)
\begin{equation*}
    N \colon \calX_\frakh \supset \dom Q \to \calX_\frakh, \qquad Nx \coloneqq 0, 
 \end{equation*}
 $x \in \dom Q$. Clearly, $\calA= \operatorname{gr}(N)$ is not closed and its closure is the zero operator on $\calX_{\frakh}$. \qed
\end{rem}
\section{Finite-dimensional systems and matrix representations}\label{sec:matrix}
\noindent Throughout this section, let $(\calM,\calL)$ be a geometric representation of a dissipative
Hamiltonian system on $\calX=\C^{n}$, equipped with the Euclidean inner product
$\langle x,y\rangle=y^{*}x$, by which $\calX$ is identified with its dual. We
assume that the Lagrange structure $\calL\subset \C^n \times \C^n $ is coercive. We first describe the objects of Sections~\ref{sec:energy} and~\ref{sec:main} intrinsically and then in terms of kernel and image representations of $\calM$ and $\calL$. In the following, $P^{\dagger}$ denotes the Moore--Penrose inverse of a matrix $P$, and $\Pi$ the orthogonal projection onto $\ran{P}$. 


\begin{prop}\label{prop:matrix-intrinsic}
Let $(\calM, \calL) \subset (\C^{n} \times \C^n)^2$ be a geometric representation of a dissipative Hamiltonian system with $\calL$ being coercive. Define $P\coloneqq\calL^{-1} \in\C^{n\times n}$. Then the following assertions hold.
\begin{enumerate}
    \item[(a)] $P$ is Hermitian and nonnegative, and
    \begin{align*}
        \calL &= \operatorname{ran}\begin{smallbmatrix}
        P \\ I
    \end{smallbmatrix} = \{(Pe,e)\colon e\in \C^n \}, \\
\dom{\calL}&=\ran{P}, \qquad \mul{\calL}=\ker P.
    \end{align*}
    \item[(b)] The form associated with $\calL$ is
    \begin{equation*}
        \frakh\colon\ran{P}\times\ran{P}\to\C,\qquad  \frakh[x,y]=\langle P^{\dagger}x,y\rangle.
    \end{equation*}
    Precisely,
    \begin{equation}\label{eq:form_repr_findim}
        \frakh[Pe,Pe']=(e')^{*}Pe, \qquad e,e'\in \C^n .
    \end{equation}
    The energy space is
    $\calX_{\frakh}=(\ran{P},\langle\cdot,\cdot\rangle_{\frakh})$ with
    $\langle x,y\rangle_{\frakh}=\frakh[x,y]$, and the Hamiltonian
    \eqref{eq:Hamiltonian} is given by
    \begin{equation*}
        H_{\frakh}(x)=\tfrac12\langle P^{\dagger}x,x\rangle, \qquad x\in\ran{P},
    \end{equation*}
    so that $H_{\frakh}(Pe)=\tfrac12e^{*}Pe$.
    \item[(c)] Identify $\calX_{\frakh}'$ with $\ran{P}$ by representing
    $\varphi\in\calX_{\frakh}'$ as $\varphi=\langle y,\cdot\,\rangle$ with $y\in\ran{P}$. Then
    $\iota\colon \calX_{\frakh}\to  \C^n $ denotes the inclusion mapping, $\iota'=\Pi\colon \C^n \to\ran{P}$ its adjoint,
    and $R_{\frakh}\colon\calX_{\frakh}\to\ran{P}$ is the restriction of $P^{\dagger}$
    to $\ran{P}$.
    \item[(d)] The relation $\calA\subset\calX_{\frakh}\times\calX_{\frakh}$ in \eqref{eq:A} is
    \begin{equation*}
        \calA=\bigl\{(Pe,-Pv)\colon e,v\in \C^n ,\ (e,-Pv)\in\calM\bigr\},
    \end{equation*}
    and $\calA$ is maximally accretive in $\calX_{\frakh}$. 
    \item[(e)] For every $x_0\in\dom{\calA}$, there is a unique
    $x\in C^{1}([0,\infty);\calX_{\frakh})$ with $x(0)=x_0$ and
    $(x(t),-\dot x(t))\in\calA$ for all $t\geq0$, and $t\mapsto H_{\frakh}(x(t))$ is
    nonincreasing.
\end{enumerate}
\end{prop}
\begin{proof}
(a) By Lemma~\ref{lem:energy}(a), $P\in\C^{n\times n}$ is Hermitian and
nonnegative, $\dom{\calL}=\ran{P}$ and $\mul{\calL}=\ker P$, and
$\calL=(\calL^{-1})^{-1}=\{(Pe,e)\colon e\in\calX\}$.

(b) By Theorem~\ref{thm:first-rep}, $\dom{\calL}$ is a core of $\frakh$, i.e., dense in $\dom{\frakh}$ with respect
to $\|\cdot\|_{\frakh}$. Since every subspace of $\C^{n}$ is closed, this yields $\dom{\frakh}=\dom{\calL}$, and
$\dom{\calL}=\ran{P}$ by Lemma~\ref{lem:energy}(a). Since $P$ is Hermitian, $$\C^n=\ran{P}\oplus\ker P=\dom{\calL}\oplus\mul{\calL}$$ is an orthogonal decomposition,
$\Pi=PP^{\dagger}=P^{\dagger}P$ is the orthogonal projection onto $\dom{\calL}$, and $P^{\dagger}$ is the inverse of
$P$ on $\ran{P}$ and vanishes on $\ker P$. Using \eqref{eq:first-rep}, splitting the effort of $(x,e)\in\calL$ as
$e=P^{\dagger}x+(I-\Pi)e$ yields for $x=Pe$ and $y\in\ran{P}$ that 
\begin{equation*}
    \frakh[x,y]=\langle e,y\rangle=\langle\Pi e,y\rangle=\langle P^{\dagger}x,y\rangle.
\end{equation*}
The remaining assertions follow by definition together with the identity $PP^\dagger P=P$.

(c) For $e\in\calX$, $x,y\in\ran{P}$, we have $$(\iota'e)(y)=\langle e,y\rangle=\langle\Pi e,y\rangle$$
and $(R_{\frakh}x)(y)=\frakh[x,y]=\langle P^{\dagger}x,y\rangle$ with $\Pi e,P^{\dagger}x\in\ran{P}$.

(d) By Lemma~\ref{lem:energy}(b), $(x,f)\in\calA$ if and only if $x=Pe$ for some
$e\in\calX$, $f\in\ran{P}$, i.e., $f=-Pv$ for some $v\in\calX$, and $(e,f)\in\calM$. Following Theorem~\ref{thm:main}(d) we show that
\begin{equation*}
    \dom{\frakh} \subset \ran{P+\calM}
\end{equation*}
to prove maximality. To this end, let $u\in\ker(P+\calM)^{*}=\ker(P+\calM^{*})$, where the identity holds by the boundedness of $P$. By definition $(u,-Pu)\in\calM^{*}$. Recall that maximal accretivity of $\calM$ in $\C^n$ yields accretivity of $\calM^*$ in $\C^n$, \cite[Prop. 1.6.7]{BehrHdS20}. Thus, $ 0 \ge \langle Pu,u\rangle =  \| P^{1/2} u \|^2$ implies $u \in \ker P$ and hence, $$\ker(P+\calM)^{*} \subset \ker P.$$
As all subspaces of $\C^n$ are closed, 
\begin{align*}
    \ran{P+\calM}&=(\ker(P+\calM)^{*})^{\perp}\supset(\ker P)^{\perp}\\
    &=\ran{P}=\dom{\frakh}.
\end{align*}

(e) This follows from (d) and Corollary~\ref{cor:well-posed}.
\end{proof}

Since $\calL$ is self-adjoint and $\calM$ is maximally accretive, both are
$n$-dimensional subspaces of $ \C^n \times \C^n $; cf.\
\citet[Prop.~3.3]{van2023linear}. Hence, for some $k,m\geq n$, there exist matrices
$F,G\in\C^{k\times n}$ and $E,Q\in\C^{n\times m}$
such that
\begin{subequations}\label{eq:reps}
\begin{align}
    \calM&=\ker\begin{bmatrix} F & G\end{bmatrix}\label{eq:kernel-rep}\\
    &=\bigl\{(e,f)\in \C^n \times \C^n \colon Fe+Gf=0\bigr\},\nonumber\\
    \calL&=\operatorname{ran}\begin{bmatrix} E\\ Q\end{bmatrix}\label{eq:image-rep}\\
    &=\bigl\{(Ez,Qz)\in \C^n \times \C^n \colon z\in\C^m \bigr\}.\nonumber
\end{align}
\end{subequations}
Here, $\operatorname{rank}\begin{bmatrix} F & G\end{bmatrix}=n$ and
$FG^{*}+GF^{*}\leq0$ in $\C^{k\times k}$, cf.\ \citet[Prop.~6.5]{mehrmann2026nonlinear},
as well as $\operatorname{rank}\begin{bsmallmatrix} E\\ Q\end{bsmallmatrix}=n$ and
$E^{*}Q=Q^{*}E$ in $\C^{m\times m}$, cf.\ \citet{van2018generalized}. The case
$k,m>n$ allows for redundant equations and parameters. With $x=Ez$, $e=Qz$ and
$f=-\dot x$, the dynamics of \eqref{eq:pH_dynamics} is represented by the differential-algebraic equation
\begin{equation}\label{eq:matrix-DAE}
    GE\dot z=FQz
\end{equation}
of size $k\times m$ in the parameter $z \in \C^m$.

Before investigating \eqref{eq:matrix-DAE}  in more detail, we characterize the coercivity of the Lagrange structure in terms of its image representation \eqref{eq:image-rep} and give an interpretation of this characterization. 

\begin{lem}\label{lem:coercive-rep}
Let $\calL=\operatorname{ran}\begin{bsmallmatrix} E\\ Q\end{bsmallmatrix}$ be a Lagrange structure with
$E,Q\in\C^{n\times m}$. Then the following are equivalent:
\begin{enumerate}
    \item[(i)] $\calL$ is coercive;
    \item[(ii)] there exists $\gamma>0$ such that $E^{*}Q\geq\gamma E^{*}E$;
    \item[(iii)] $E^{*}Q\geq0$ and $\ker Q\subset\ker E$;
    \item[(iv)] $E^{*}Q\geq0$ and $Q$ is surjective.
\end{enumerate}
In this case, $P\coloneqq\calL^{-1}$ satisfies $P=EQ^{\dagger}$, $E=PQ$ and $\ran{P}=\ran{E}$. For $m=n$,
condition (iv) means that $E^{*}Q\geq0$ and $Q$ is invertible, and then $P=EQ^{-1}$.
\end{lem}
\begin{proof}
(i)$\Leftrightarrow$(ii): Since $\calL=\{(Ez,Qz)\colon z\in\C^{m}\}$ and $\langle Qz,Ez\rangle=z^{*}E^{*}Qz$,
\eqref{eq:L-coercive} with constant $\gamma$ is equivalent to $z^{*}E^{*}Qz\geq\gamma\|Ez\|^{2}= \gamma z^{*}E^{*}Ez$ for all
$z\in\C^{m}$.

(iii)$\Leftrightarrow$(iv): As $\operatorname{rank}\begin{bsmallmatrix} E\\ Q\end{bsmallmatrix}=n$,
\begin{equation*}
    \dim \ker \begin{smallbmatrix}
        E \\ Q
    \end{smallbmatrix} = \dim \ker E \cap \ker Q = m-n, 
\end{equation*}
whereas $\dim\ker Q=m-\dim\ran{Q}\geq m-n$. Hence, $\ker Q\subset\ker E$ holds if
and only if $\dim\ker Q=m-n$, i.e., if and only if $Q$ is surjective.

(ii)$\Rightarrow$(iii): Clearly, $E^{*}Q\geq\gamma E^{*}E\geq0$, and $Qz=0$ implies that
$\gamma\|Ez\|^{2}\leq z^{*}E^{*}Qz=0$ which shows that $\ker Q\subset\ker E$.

(iv)$\Rightarrow$(ii): If $z \in \ker E^{*}Q$, then $E^{*}Q=Q^{*}E$ yields $$\langle Ez,Qw\rangle=w^{*}E^{*}Qz=0  \qquad \text{for all } w\in\C^{m},$$ so that $Ez=0$ by the surjectivity of $Q$. Hence, $\ker E^{*}Q\subset\ker E$. We now prove (ii). To this end, let $E \neq 0$. Writing $z=v+k$ with $v\perp\ker E^{*}Q$ and $k\in\ker E^{*}Q$, we obtain
\begin{align*}
    z^{*}E^{*}Qz&=v^{*}E^{*}Qv\geq\mu\|v\|^{2}\\
    &{\geq}\mu\|E\|^{-2}\|Ev\|^{2}=\mu\|E\|^{-2}\|Ez\|^{2},
\end{align*}
where $\mu>0$ is the smallest positive eigenvalue of $E^{*}Q$ and where we have used that $\| Ev \| \leq \| E \| \| v\|$ for all $v \in \C^m$. 
Thus, (ii) holds with $\gamma=\mu\|E\|^{-2}$ if $E\neq0$, and
trivially if $E=0$.

Finally, if $\calL$ is coercive, then $P=\calL^{-1}$ is an operator by Lemma~\ref{lem:energy}(a), and
$(Ez,Qz)\in\calL$ yields that $Ez=PQz$, i.e., $E=PQ$. Since $Q$ is surjective, $QQ^{\dagger}=I$ implies
that $P=EQ^{\dagger}$ and $\ran{P}=\ran{E}$.
\end{proof}
Note that the properties in Lemma~\ref{lem:coercive-rep} can be numerically checked by the CS decomposition, see e.g.
\cite{GolV96} and \cite{kato1995} for the operator theoretic version.

Condition (ii) is \eqref{eq:L-coercive} written in the parameter $z$: the Hamiltonian $\tfrac12z^{*}E^{*}Qz$
bounds the norm of the state $x=Ez$ from below. In particular, it may be degenerate only along
$\ker E$, i.e., along parameter directions that do not change the state, such as the Lagrange multipliers
in Example~\ref{ex:mech-kinematic}.

\begin{rem}\label{rmk:kernels}
For square pencils $\lambda E-Q$ with $E^{*}Q=Q^{*}E\geq0$, the parameter space in general splits into four parts,
on which $E$ and $Q$ are both invertible, only $Q$ vanishes, only $E$ vanishes, or both vanish; see the
condensed form in \citet[Eq.~(5.6)]{MehlMehrWojt18}. For a coercive Lagrange structure with $m=n$, only the first
and the third part remain. Indeed, a common kernel is excluded by the rank condition, which is equivalent to
the regularity of $\lambda E-Q$ \citep[Prop.~3.1, Cor.~3.6]{MehlMehrWojt18}, and $\ker Q\not\subset\ker E$ is excluded by
Lemma~\ref{lem:coercive-rep}(iii). 
\end{rem}

\begin{prop}\label{prop:matrix}
Let $(\calM,\calL)$ be a geometric representation of a dissipative Hamiltonian system on $\C^{n}$, where $\calM$ and $\calL$ are represented as in
\eqref{eq:reps} with $E^{*}Q\geq0$ and $Q$ surjective. Then the following assertions hold.
\begin{enumerate}
    \item[(a)] The energy space is $\calX_{\frakh}=\ran{E}$, and, for $z,z'\in\C^{m}$, the inner product and the
    Hamiltonian \eqref{eq:Hamiltonian} are given by
    \begin{align*}
        \langle Ez,Ez'\rangle_{\frakh}&=(z')^{*}E^{*}Qz,\\
        H_{\frakh}(Ez)&=\tfrac12z^{*}E^{*}Qz.
    \end{align*}
    The lower bound of $\frakh$ is the largest $\gamma>0$ with $E^{*}Q\geq\gamma E^{*}E$.
    \item[(b)] The relation $\calA\subset\calX_{\frakh}\times\calX_{\frakh}$ is
    \begin{equation*}
        \calA=\bigl\{(Ez,-Ew)\colon z,w\in\C^{m},\ FQz=GEw\bigr\}.
    \end{equation*}
    \item[(c)] If $z\in C^{1}([0,\infty);\C^{m})$ solves \eqref{eq:matrix-DAE}, then $x\coloneqq Ez$ is the unique
    solution in Proposition~\ref{prop:matrix-intrinsic}(e) with $x_0=Ez(0)$, and
    \begin{equation*}
        \tfrac{\mathrm{d}}{\mathrm{d}t}\,H_{\frakh}(Ez(t))=\operatorname{Re}\,\bigl(Qz(t)\bigr)^{*}E\dot z(t)\leq0.
    \end{equation*}
\end{enumerate}
\end{prop}
\begin{proof}
By Lemma~\ref{lem:coercive-rep}, $\calL$ is coercive, $P=\calL^{-1}$ satisfies $E=PQ$ and
$\ran{P}=\ran{E}$.

(a) By Proposition~\ref{prop:matrix-intrinsic}(b), $\calX_{\frakh}=\ran{P}=\ran{E}$ and
\begin{alignat*}{2}
    \langle Ez,Ez'\rangle_{\frakh}&\overset{\eqref{eq:energy_inner_product}}{=}\frakh[PQz,PQz']&&\overset{\eqref{eq:form_repr_findim}}{=}(Qz')^{*}PQz\\
    &\overset{\hphantom{\eqref{eq:energy_inner_product}}}{=}(z')^{*}Q^{*}Ez&&\overset{\hphantom{\eqref{eq:form_repr_findim}}}{=}(z')^{*}E^{*}Qz,
\end{alignat*}
using $Q^{*}E=E^{*}Q$. The formula for $H_{\frakh}$ follows with $z'=z$. Consequently,
$\frakh[Ez,Ez]\geq\gamma\|Ez\|^{2}$ for all $z\in\C^{m}$ if and only if $E^{*}Q\geq\gamma E^{*}E$, which yields
the assertion on the lower bound.

(b) By Proposition~\ref{prop:matrix-intrinsic}(d), 
\begin{equation*}
    \calA=\{(Pe,-Pv)\colon(e,-Pv)\in\calM\}.
\end{equation*}
Since $Q$ is surjective, every $e,v\in\C^{n}$ can be written as $e=Qz$ and $v=Qw$ with 
$z,w\in\C^{m}$ and then $Pe=Ez$ and $Pv=Ew$. Hence, $(e,-Pv)=(Qz,-Ew)\in\calM$ if and only if $FQz=GEw$ by \eqref{eq:kernel-rep}.

(c) If $z$ solves \eqref{eq:matrix-DAE}, then $(Ez,-E\dot z)\in\calA$ by (b), so that $Ez=x$ by
Proposition~\ref{prop:matrix-intrinsic}(e). Finally, \eqref{eq:power-balance} with $x=Ez$, $f=-E\dot z$ and
$e=Qz$ and accretivity of $\calM$ yield
\begin{equation*}
    \tfrac{\mathrm{d}}{\mathrm{d}t}H_{\frakh}(Ez)=\operatorname{Re}\langle E\dot z,Ez\rangle_{\frakh}
    =\operatorname{Re}\langle E\dot z,Qz\rangle\leq0. \qedhere
\end{equation*}
\end{proof}
In particular, the Hamiltonian $H(z)=\tfrac12z^{*}E^{*}Qz$ of the DAE \eqref{eq:matrix-DAE} in the parameter $z$, which is
introduced in \citet[Eq.~(17)]{van2018generalized}, with $P,S$ there corresponding to $E,Q$, satisfies
$H=H_{\frakh}\circ E$. Note that our results concern the state $x=Ez$, i.e., the differential inclusion \eqref{eq:pH_dynamics}, and not the DAE \eqref{eq:matrix-DAE} in the parameter $z$. Since $z$ is only determined up to $\ker E\cap\ker Q$, the DAE in $z$ has nonunique solutions whenever $E$ and $Q$ have a common kernel. In this case, the associated pencil is singular,
cf.\ \citet[Cor.~3.6]{MehlMehrWojt18}, and the DAE in $z$ is not well posed, whereas $x=Ez$ is uniquely determined by
Proposition~\ref{prop:matrix}(c). For $m=n$, a common kernel means that $\operatorname{ran}\begin{bsmallmatrix} E\\ Q\end{bsmallmatrix}$
is only isotropic and not a Lagrange structure, so that our results do not apply.
\begin{exmp}\label{ex:mech-kinematic}
We consider the linear mechanical system with kinematic constraints from
\citet[Example~8]{mehrmann2023differential} without external forces,
\begin{equation*}
    M\ddot q+D\dot q+Wq=G^{*}\lambda, \qquad G\dot q=0,
\end{equation*}
where $M,D,W\in\C^{d\times d}$ are Hermitian with $M,W$ positive definite, 
$D\geq0$, and $G\in\C^{\ell\times d}$ of full row rank. With the parameter
\begin{equation*}
    z=(\dot q,q,\lambda)\in\calZ=\C^{n}, \qquad  n=2d+\ell,
\end{equation*}
the first-order formulation in \citet{mehrmann2023differential} reads $E\dot z=(J-R)Qz$ with
\begin{align*}
    E&=\begin{bmatrix} M & 0 & 0\\ 0 & I & 0\\ 0 & 0 & 0\end{bmatrix}, &
    Q&=\begin{bmatrix} I & 0 & 0\\ 0 & W & 0\\ 0 & 0 & I\end{bmatrix},\\
    J&=\begin{bmatrix} 0 & -I & G^{*}\\ I & 0 & 0\\ -G & 0 & 0\end{bmatrix}, &
    R&=\begin{bmatrix} D & 0 & 0\\ 0 & 0 & 0\\ 0 & 0 & 0\end{bmatrix}.
\end{align*}
This is \eqref{eq:matrix-DAE} on $\calX=\C^{n}$ for the relations
\begin{equation*}
    \calL=\operatorname{ran}\begin{bmatrix} E\\ Q\end{bmatrix}, \quad
    \calM=\ker\begin{bmatrix} J-R & I\end{bmatrix}=\operatorname{gr}(R-J).
\end{equation*}
Since $E^{*}Q=\operatorname{diag}(M,W,0)=Q^{*}E\geq0$,
$\operatorname{rank}\begin{bsmallmatrix} E\\ Q\end{bsmallmatrix}=n$ and $Q$ is invertible,
$\calL$ is a coercive Lagrange structure by Proposition~\ref{prop:matrix}(a), and
$\calM$ is maximally accretive, since 
\begin{equation*}
    (J-R)+(J-R)^{*}=-2R\leq0.
\end{equation*}

\emph{Energy space.} We have
\begin{equation*}
    P=EQ^{-1}=\operatorname{diag}(M,W^{-1},0),
\end{equation*}
and the state $x=Ez=(M\dot q,q,0)=(p,q,0)$ consists of momenta and positions.
Hence,
\begin{align*}
    \calX_{\frakh}&=\C^{d}\times\C^{d}\times\{0\},\\
    \mul{\calL}&=\{0\}\times\{0\}\times\C^{\ell},\\
    \langle(p,q,0),(p',q',0)\rangle_{\frakh}&=(p')^{*}M^{-1}p+(q')^{*}Wq,
\end{align*}
and the Hamiltonian \eqref{eq:Hamiltonian} is $H_{\frakh}\colon\calX_{\frakh}\to[0,\infty)$ with
\begin{align*}
    H_{\frakh}(p,q,0)=\tfrac12\bigl(p^{*}M^{-1}p+q^{*}Wq\bigr).
\end{align*}
Note that $$H_{\frakh}(Ez)=\tfrac12(\dot q^{*}M\dot q+q^{*}Wq)$$ is the sum of kinetic and potential energy. In particular, the Lagrange multiplier $\lambda$, which is an effort variable, spans the multi-valued part of $\calL$ and is therefore invisible
in the energy space. This is why the Hamiltonian does not involve $\lambda$.

\emph{Dynamics.} By Proposition~\ref{prop:matrix}(b), with $F=J-R$ and $G=I$, we have
$(Ez,-Ew)\in\calA$ if and only if $Ew=(J-R)Qz$. Since
\begin{equation*}
    (J-R)Qz=(-D\dot q-Wq+G^{*}\lambda,\ \dot q,\ -G\dot q),
\end{equation*}
such a $w$ exists if and only if $(J-R)Qz\in\ran{E}=\calX_{\frakh}$, i.e., $G\dot q=0$, which is the last row of
$E\dot z=(J-R)Qz$. Hence,
Proposition~\ref{prop:matrix}(b) yields
\begin{align*}
    \calA=\bigl\{&\bigl((p,q,0),(f_p,-M^{-1}p,0)\bigr)\colon \\
    &f_p=DM^{-1}p+Wq-G^{*}\lambda, GM^{-1}p=0,\ \lambda\in\C^{\ell}\bigr\}.
\end{align*}
Thus, the kinematic constraint $G\dot q=GM^{-1}p=0$ results from restricting the
flows to the energy space, and the constraint forces form the multi-valued part,
\begin{align*}
    \dom{\calA}&=\ker GM^{-1}\times\C^{d}\times\{0\},\\
    \mul{\calA}&=\ran{G^{*}}\times\{0\}\times\{0\}.
\end{align*}
\emph{Operator part.} By Section~\ref{sec:relations}, applied in $\calX_{\frakh}$, the operator part of $\calA$ is
given by $\calA_{\mathrm{op}}x=P_{\mathrm{op}}f$ for any $(x,f)\in\calA$, where $P_{\mathrm{op}}$ is the orthogonal
projection in $\calX_{\frakh}$ onto $(\mul{\calA})^{\perp_{\frakh}}=\dom{\calA}$. Since the energy inner product acts
blockwise as $\langle M^{-1}\cdot,\cdot\rangle$ on momenta and $\langle W\cdot,\cdot\rangle$ on positions, we have
$P_{\mathrm{op}}(p,q,0)=(\Pi_Mp,q,0)$, where, see e.g. \cite{CamM09},
\begin{equation*}
    \Pi_M\coloneqq I-G^{*}(GM^{-1}G^{*})^{-1}GM^{-1}
\end{equation*}
is the $\langle M^{-1}\cdot,\cdot\rangle$-orthogonal projection onto $\ker(GM^{-1})$ along $\ran{G^{*}}$. As
$\Pi_MG^{*}=0$, the constraint force $G^{*}\lambda$ is removed, and
\begin{equation*}
    \calA_{\mathrm{op}}(p,q,0)=\bigl(\Pi_Mf_p,\,-M^{-1}p,\,0\bigr)
\end{equation*}
for $(p,q,0)\in\dom{\calA}$.
Hence, $\dot x=-\calA_{\mathrm{op}}x$ yields the projected equations of motion
\begin{equation*}
    \dot p=-\Pi_M\bigl(DM^{-1}p+Wq\bigr), \qquad \dot q=M^{-1}p,
\end{equation*}
which preserve the constraint $GM^{-1}p=0$, since $\ran{\Pi_M}=\ker(GM^{-1})$. They generate a contraction
semigroup on $\dom{\calA}$ with respect to the energy norm, so that $H_{\frakh}$ is nonincreasing along solutions. 
\end{exmp}

\section{Algebraic constraints and Lagrange multipliers}\label{sec:multipliers}
\noindent In \citet{van2018generalized}, algebraic constraints of dissipative Hamiltonian differential-algebraic systems are classified
into Lagrange algebraic constraints, arising from a singular Lagrange structure, and Dirac algebraic
constraints, arising from a singular Dirac structure, and the corresponding Lagrange multipliers are
introduced as additional variables. We briefly show how both are encoded in the operator parts and
multi-valued parts of $\calL$ and $\calM$.

Throughout this subsection, let $(\calM,\calL)$ be a geometric representation of a dissipative Hamiltonian system on $\C^{n}$ with coercive $\calL$, and let
$P=\calL^{-1}$. Since all subspaces of $\C^{n}$ are closed, Section~\ref{sec:relations} yields the orthogonal
decompositions
\begin{align*}
    \C^{n}&=\dom{\calL}\oplus\mul{\calL}, &
    \calL&=\calL_{\mathrm{op}}\hplus\bigl(\{0\}\times\mul{\calL}\bigr),\\
    \C^{n}&=\dom{\calM}\oplus\mul{\calM}, &
    \calM&=\calM_{\mathrm{op}}\hplus\bigl(\{0\}\times\mul{\calM}\bigr),
\end{align*}
with the operator parts $\calL_{\mathrm{op}}$ in $\dom{\calL}$ and $\calM_{\mathrm{op}}$ in $\dom{\calM}$. By
Proposition~\ref{prop:matrix-intrinsic},  it follows that
\begin{equation*}
    \dom{\calL}=\ran{P}, \qquad \mul{\calL}=\ker P       
\end{equation*}
and $\calL_{\mathrm{op}}=P^{\dagger}|_{\ran{P}}$.

\begin{prop}\label{prop:multipliers}
    A pair $(x,f)\in\C^{n}\times\C^{n}$ belongs to $\calM\calL$ if and only if there exist
    $\mu\in\mul{\calL}$ and $\lambda\in\mul{\calM}$ such that
    \begin{subequations}\label{eq:aug-general}
    \begin{align}
        f&=\calM_{\mathrm{op}}(\calL_{\mathrm{op}}x+\mu)+\lambda,\label{eq:aug-diff}\\
        x&\in\dom{\calL},\label{eq:aug-lagrange-c}\\
        \calL_{\mathrm{op}}x+\mu&\in\dom{\calM}.\label{eq:aug-dirac-c}
    \end{align}
    \end{subequations}
\end{prop}
\begin{proof}
By the decompositions, $(x,e)\in\calL$ if and only if $x\in\dom{\calL}$ and $e=\calL_{\mathrm{op}}x+\mu$ for
some $\mu\in\mul{\calL}$, and $(e,f)\in\calM$ if and only if $e\in\dom{\calM}$ and $f=\calM_{\mathrm{op}}e+\lambda$ for
some $\lambda\in\mul{\calM}$.
\end{proof}

In Proposition~\ref{prop:multipliers}, the differential equation \eqref{eq:aug-diff} with $f=-\dot x$ contains the Lagrange multiplier $\mu\in\mul{\calL}$ and the constraint force $\lambda\in\mul{\calM}$ while \eqref{eq:aug-lagrange-c} and \eqref{eq:aug-dirac-c} are
the Lagrange and Dirac algebraic constraints. Let the columns of $N_{\calM}\in\C^{n\times\ell_{\calM}}$ and
$N_{\calL}\in\C^{n\times\ell_{\calL}}$ be orthonormal bases of $\mul{\calM}$ and $\mul{\calL}$, respectively. Write $\lambda=N_{\calM}\hat\lambda$
and $\mu=N_{\calL}\hat\mu$ for some $\hat \lambda \in \C^{\ell_{\calM}}, \hat \mu \in \C^{\ell_{\calL}}$. To obtain a block representation on the augmented state space, we extend the operator parts to all of
$\C^{n}$ by zero on the multi-valued parts, which yields the matrices
\begin{equation*}
    \calL_{\mathrm{op}}(I-N_{\calL}N_{\calL}^{*})=P^{\dagger}, \quad M_0\coloneqq\calM_{\mathrm{op}}(I-N_{\calM}N_{\calM}^{*}),
\end{equation*}
see also \citet[Props.~3.1 and~3.2]{van2018generalized}. 
Then \eqref{eq:pH_dynamics} becomes the DAE
\begin{equation}\label{eq:aug-dae}
    E\tfrac{\mathrm{d}}{\mathrm{d}t}
     \hat w
    =J_{\mathrm{a}}Q_{\mathrm{a}}\hat w
\end{equation}
in the augmented state $\hat w\coloneqq (x,\hat\lambda,\hat\mu)\in\C^{n}\times\C^{\ell_{\calM}}\times\C^{\ell_{\calL}}$, where $E=\diag(I,0,0)$,
\begin{align*}
    J_{\mathrm{a}}=\begin{bmatrix} -M_0 & -N_{\calM} & 0\\ N_{\calM}^{*} & 0 & 0\\ 0 & 0 & I\end{bmatrix}, \qquad 
    Q_{\mathrm{a}}=\begin{bmatrix} P^{\dagger} & 0 & N_{\calL}\\ 0 & I & 0\\ N_{\calL}^{*} & 0 & 0\end{bmatrix}.
\end{align*}
Indeed, with $e=P^{\dagger}x+\mu$, the three rows of \eqref{eq:aug-dae} are \eqref{eq:aug-diff}, $N_{\calM}^{*}e=0$ is equivalent to \eqref{eq:aug-dirac-c}, and $N_{\calL}^{*}x=0$ coincides with \eqref{eq:aug-lagrange-c}, where $M_0e=\calM_{\mathrm{op}}e$, $P^{\dagger}x=\calL_{\mathrm{op}}x$ by the latter two. This is the combined augmented system of \citet[Eq.~(36)]{vanderschaft2018preprint} with $-M_0$, $-N_{\calM}$, $P^{\dagger}$, $N_{\calL}$ in the roles of $J$, $G$, $Q$, $M$.


\section{Symplectic wave equation}\label{sec:wave}
\noindent Let $\Omega\subset\R^{d}$ be a bounded domain, and consider the wave equation
\begin{equation}\label{eq:wave}
    \rho\,\partial_t^{2}u=\kappa\Delta u \quad\text{in }\Omega, \qquad u=0 \quad\text{on }\partial\Omega,
\end{equation}
with constant mass density $\rho>0$ and stiffness $\kappa>0$. For $d=1$, this describes the longitudinal vibrations of an elastic rod with clamped ends. In the symplectic formulation, the state consists of the displacement $u$ and the
momentum $p=\rho\,\partial_tu$. Let $\Delta_D$ be the Dirichlet Laplacian, which is self-adjoint in $L^{2}(\Omega)$ with $\dom{\Delta_D}=\{u\in H_0^{1}(\Omega)\colon\Delta u\in L^{2}(\Omega)\}$ and satisfies $-\Delta_D\geq\lambda_1>0$, where $\lambda_1$ is its smallest eigenvalue.

On $\calX=L^{2}(\Omega)\times L^{2}(\Omega)$, let $\calM\coloneqq\operatorname{gr}(-J)$ and $\calL\coloneqq\operatorname{gr}(Q)$, where $J\coloneqq\begin{smallbmatrix} 0 & 1\\ -1 & 0\end{smallbmatrix}$ and $Q\coloneqq\begin{smallbmatrix} -\kappa\Delta_D & 0\\ 0 & \rho^{-1}\end{smallbmatrix}$ with $\dom{Q}=\dom{\Delta_D}\times L^{2}(\Omega)$. Since $J\in\calB(\calX)$ is a skew-adjoint multiplication operator, $\calM$ is maximally accretive. Moreover, $\calL$ is a Lagrange structure, and for $x=(u,p)\in\dom{Q}$:
\begin{equation*}
    \langle Qx,x\rangle_\calX=\kappa\|\nabla u\|_{L^2(\Omega;\C^d)}^{2}+\rho^{-1}\|p\|_{L^2(\Omega)}^{2}\geq\gamma\|x\|_\calX^{2}
\end{equation*}
with $\gamma\coloneqq\min\{\kappa\lambda_1,\rho^{-1}\}$. Hence, \eqref{eq:L-coercive} holds. 
To introduce the energy space, recall that the form representation of $-\Delta_D$ is $(u,v)\mapsto\langle\nabla u,\nabla v\rangle$ on $H_0^{1}(\Omega)$, so that the form associated with $\calL$ is
\begin{align*}
    \dom{\frakh}&=H_0^{1}(\Omega)\times L^{2}(\Omega),\\
    \frakh[(u,p),(v,r)]&=\kappa\langle\nabla u,\nabla v\rangle_{L^2(\Omega;\C^d)}+\rho^{-1}\langle p,r\rangle_{L^2(\Omega)}.
\end{align*}
Hence, the energy space is $\calX_{\frakh}=H_0^{1}(\Omega)\times L^{2}(\Omega)$ with the inner product $\frakh$, and the Hamiltonian \eqref{eq:Hamiltonian} is
\begin{align*}
    &H_{\frakh}\colon\calX_{\frakh}\to[0,\infty),\\
    &H_{\frakh}(u,p)=\frac12\int_\Omega\kappa|\nabla u|^{2}+\rho^{-1}|p|^{2}\,\mathrm{d}\xi,
\end{align*}
i.e., the sum of potential and kinetic energy, which is finite on the whole energy space and not only on $\dom{\calL}=\dom{\Delta_D}\times L^{2}(\Omega)$. Since $\calL$ is single-valued, $\dom{\frakh}$ is dense in $\calX$, and $\calX_{\frakh}'=H^{-1}(\Omega)\times L^{2}(\Omega)$, where the second component is
identified with $L^{2}(\Omega)$ via the inner product of $L^{2}(\Omega)$. Then $\iota'\colon\calX\to\calX_{\frakh}'$ is the embedding $L^{2}(\Omega)\hookrightarrow H^{-1}(\Omega)$ in the first and the identity in the second component, and
\begin{align*}
    R_{\frakh}\colon\calX_{\frakh}\to\calX_{\frakh}',\qquad R_{\frakh}(u,p)=(-\kappa\Delta_{-1}u,\rho^{-1}p),
\end{align*}
where
\begin{align*}
    -\Delta_{-1}\colon H_0^{1}(\Omega)\to H^{-1}(\Omega), \quad  (-\Delta_{-1}u)(v)=\langle\nabla u,\nabla v\rangle,
\end{align*}
is the weak Dirichlet Laplacian, which coincides with  the unique bounded extension of $-\Delta_D$; cf.\ Lemma~\ref{lem:energy}(c). For $x\in\dom{Q}$, we have $-JQx=(-\rho^{-1}p,-\kappa\Delta_Du)$ which lies in $\dom{\frakh}$ if and only if $p\in H_0^{1}(\Omega)$. Hence, $\dom{\calA}=\dom{\Delta_D}\times H_0^{1}(\Omega)$, $-\calA(u,p)=(\rho^{-1}p,\kappa\Delta_Du)$, that is, $\calA=-JQ|_{\dom{\calA}}$, which is the classical wave operator in the energy space. 
It is well-known that $\calA$ is skew-adjoint in $\calX_{\frakh}$, and $-\calA$ generates a unitary group on $\calX_{\frakh}$ by Stone's theorem, see e.g. \cite{Yos12}. In particular, \eqref{eq:wave} is well posed in $H_0^{1}(\Omega)\times L^{2}(\Omega)$, and the Hamiltonian $H_{\frakh}$ is conserved along solutions. 

\begin{rem}\label{rmk:dae-directions}
In this example, the focus is on the unbounded energy form, whereas $\calM$ and $\calL$ are operators. Theorem~\ref{thm:main} equally applies to infinite-dimensional systems in which $\calM$ or $\calL$ is genuinely multivalued, i.e., to systems with Dirac or Lagrange algebraic constraints. Natural examples are the Stokes equations in the formulation of \citet{ZwaM24}, where the pressure acts as the Lagrange multiplier of the incompressibility constraint, and heat diffusion in the temperature--heat flux formulation, where Fourier's law enters $\calM$ as a closure relation.
\end{rem}


\section{Conclusion and Outlook}\label{sec:conclusion}
The well-posedness of the geometric representation of dissipative Hamiltonian systems is studied. 
Such systems  are described by a pair of linear relations, a maximally accretive relation and a Lagrange structure. This representation does not reflect the dissipative nature of the dynamics in the underlying state space, which is an obstacle to establishing well-posedness, in particular in infinite dimensions. 
 We show that a coercive Lagrange structure induces an energy space in which the dynamical part is accretive, and we characterize when it generates a contraction semigroup. In this case, the system is well posed in the energy space, and its energy, which equals the norm on this space, is non-increasing along solutions. We illustrate our approach for  finite-dimensional systems  and the symplectic formulation of the wave equation.

Further questions of interest are  Lagrange structures where  $Q$ is not coercive, or that $Q$ and $E$ have a common kernel, i.e., the structure  is only isotropic 
and the extension of the results to nonlinear systems. It is also an open problem how to choose the energy space if the lower bound of the Lagrange structure is zero or negative, or if it is not bounded from below at all.

\bibliographystyle{plainnat}
\bibliography{references}

\end{document}